\documentclass[11pt,reqno]{amsart}

\usepackage[letterpaper,margin=32mm,includeheadfoot,
headheight=12pt,headsep=15pt,footskip=16pt]{geometry}
\usepackage[T1]{fontenc}
\usepackage{lmodern}
\usepackage{amsmath,amssymb,amsthm,mathtools}
\usepackage{booktabs,needspace}
\usepackage[protrusion=false]{microtype}
\usepackage[hidelinks,pdfencoding=auto]{hyperref}
\usepackage[nameinlink,noabbrev]{cleveref}

\hypersetup{pdftitle={Polynomial Markoff Unicity in Characteristic Zero},
pdfauthor={Junmin Yan}}
\newtheorem{theorem}{Theorem}
\newtheorem{proposition}[theorem]{Proposition}
\newtheorem{lemma}[theorem]{Lemma}
\newtheorem{corollary}[theorem]{Corollary}
\newtheorem*{descent}{Descent lemma}
\newtheorem*{criterion}{Divisor criterion}
\theoremstyle{definition}
\newtheorem{example}{Example}

\newcommand{\C}{\mathbb C}
\newcommand{\Q}{\mathbb Q}
\newcommand{\Z}{\mathbb Z}
\newcommand{\FF}{\mathbb F}
\newcommand{\G}{\mathbb Z[i]}
\newcommand{\OO}{\mathcal O}
\newcommand{\eps}{\varepsilon}
\newcommand{\ip}{\infty_+}
\newcommand{\imn}{\infty_-}
\DeclareMathOperator{\lc}{lc}
\DeclareMathOperator{\ord}{ord}
\DeclareMathOperator{\lcm}{lcm}
\DeclareMathOperator{\Div}{div}
\DeclareMathOperator{\Pic}{Pic}
\DeclareMathOperator{\Nm}{N}
\newcommand{\partp}[1]{\left[#1\right]_{\geq 0}}
\title{Polynomial Markoff Unicity in Characteristic Zero}
\author{Junmin Yan}
\address{School of Mathematics and Statistics, Wuhan University, Wuhan 430072, China}
\email{glorysensitives@gmail.com}

\begin{document}

\begin{abstract}
Let \(k\) be a field of characteristic zero, \(0\ne A\in k[t]\) and
\(f\in k[t]\) nonconstant. We show that \(x^2+y^2+f^2=Afxy\) has
at most one solution in \(\overline{k}[t]\) with both degrees less
than \(\deg f\), up to interchange and simultaneous negation.
Vieta descent gives two families of polynomials indexed by
coprime integers \(p\ge q>0\). For distinct members \(P,Q\) of
these families we prove that \(P(u)=\pm Q(v)\) is impossible for
nonconstant polynomials \(u,v\).
For \(A=3\) and \(i\in k\), we give two criteria for existence
and count both the solutions of bounded height and certain relations
in the Picard group of a quadratic order.
\end{abstract}

\maketitle

\section{Introduction}\label{sec:intro}

Markoff \cite[pp.~397--398]{Markoff} showed that every positive
integral solution of
\[
x^2+y^2+z^2=3xyz
\]
can be reduced to \((1,1,1)\) by repeatedly replacing the largest
entry \(z\) by \(3xy-z\) and reordering. Does \(z\) determine the other
two entries up to order? This is the unicity conjecture associated
with Frobenius \cite{Frobenius,Aigner}. We ask the same question
for polynomials, using degree to compare the entries.

\begin{theorem}\label{thm:main}
Let \(k\) be a field of characteristic zero, \(A\in k[t]\setminus\{0\}\)
and \(f\in k[t]\setminus k\). The pairs \((x,y)\in\overline{k}[t]^2\)
satisfying
\begin{equation}\label{eq:fixed}
x^2+y^2+f^2=Afxy,\qquad \deg x\leq\deg y<\deg f,
\end{equation}
form at most one class under
\[
(x,y)\sim(y,x),\qquad (x,y)\sim(-x,-y).
\]
\end{theorem}

We put \(\deg 0=-\infty\). For a nonzero polynomial \(g\),
we write \(\lc(g)\) for its leading coefficient.
For \(A=3\) the theorem settles the question over \(\Q(i)[t]\).
The strict inequality of degrees is essential to the argument.

For constant \(A\ne0\) and \(i\in k\), Concei\c{c}\~ao, Kelly
and VanFossen \cite{CKV} obtain all nonconstant triples from
two types of fundamental triples. They show that the number of
distinct triples of degrees, written in nondecreasing order
with maximum at most \(H\), is asymptotic to \(H^2/4\).
Descent starts with the whole triple. Here we are given only
the entry of greatest degree.

McGinn \cite{McGinn} distinguished polynomials in a generalized
Markoff tree by their Chebyshev expansions. By specialization he
obtained a sequence of real trees satisfying unicity and converging
to the classical tree. In our problem each triple may have its own
parameter. The resulting polynomials can agree in every
nonconstant term. For instance, in the notation of \S\ref{sec:trees},
\(Z_{1,1}(t^2-1)-Z_{3,1}(t)=i\).

\Needspace{8\baselineskip}
\medskip
\noindent\textit{Outline of the proof.}
Sections~\ref{sec:descent}--\ref{sec:ram} prove \Cref{thm:main}.
Multiplying the entries by \(A\) reduces the coefficient to one.
Reversing Vieta descent gives the families \(Z_{p,q},P_{p,q}\)
of \S\ref{sec:trees}, indexed by coprime integers \(p\ge q>0\).
Two solutions thus give
\[
Af=P(u)=Q(v),
\]
where \(P,Q\) belong to these families up to sign and \(u,v\)
are nonconstant. The main step is to show that this equality
determines both the family and the index.

Put \(n=\deg P\), \(m=\deg Q\). If \(n=m\), the parameters differ
by an affine change. A coefficient of the centered polynomial
identifies the family and the index, and the possible changes
give equivalent pairs. If \(n>m\) and \(\gcd(m,n)>1\), the two
polynomials have a common left factor. We use reduction modulo
\(\pi=1+i\), identifying \(\G/(\pi)\) with the field
\(\FF_2\) of two elements. This leaves only \(P=Q\circ B\)
with \(\deg B=2\), which we exclude in \Cref{prop:common}.

Suppose now that \(n,m\) are coprime, with \(n\) odd. Modulo
\(1+i\), \(P\) becomes a Dickson polynomial. It follows that
each finite fiber of \(P\) has a simple point. Counting the zeros
of \(u'\) forces \emph{exactly one} such point over each critical
value of \(Q\). For \(m>2\) this requires at least two such fibers,
whereas for \(n\ge5\) there is at most one. We settle the small
degrees in \S\ref{sec:ram}.

Sections~\ref{sec:exist}--\ref{sec:pic} take \(A=3\) and \(i\in k\).
We give two tests for existence and count solutions of bounded
height with \(f\) fixed (\Cref{thm:count}). The corresponding
Pell equation leads to a count of relations in the Picard group
of a quadratic order (\Cref{thm:relations}). \Cref{ex:charfive}
shows that unicity can fail in characteristic five.

\medskip
\noindent\textit{Notation.}\quad
\begin{tabular}[t]{@{}ll@{\quad}l@{}}
\(\lc(T),\ M_T\) & Leading coefficient and monic normalization of \(T\) & \S\ref{sec:trees}\\
\(A_j(T)\) & Coefficient of \(s^{n-j}\) in \(M_T(s)\), \(n=\deg T\) & \S\ref{sec:trees}\\
\(B_T,\ C_T\) & Additive invariant and centered coefficient & \eqref{eq:invariants}\\
\(e_P(a),\ s_P(c)\) & Ramification index and simple points per fiber & \S\ref{sec:ram}\\
\(N_k(f),\ M_f(H)\) & Class counts for \eqref{eq:fixed} and by height & \S\S\ref{sec:exist}--\ref{sec:count}\\
\(\Nm(w),\ \Pic(\OO)\) & Field norm and ideal class group & \S\S\ref{sec:pell}--\ref{sec:pic}
\end{tabular}

\section{Vieta descent}\label{sec:descent}

Let \(k\) be a field of characteristic different from two. Consider
\begin{equation}\label{eq:general}
x^2+y^2+z^2=Axyz
\end{equation}
with \(0\ne A\in k[t]\). The height is
\(h(x,y,z)=\max\{\deg x,\deg y,\deg z\}\). On triples we use
permutations, double sign changes and Vieta involutions. For pairs
with \(z=f\) fixed, equivalence always means interchange and
simultaneous negation. We recall the descent of Concei\c{c}\~ao,
Kelly and VanFossen \cite{CKV}, keeping track of the height
when \(A\) is nonconstant.

\begin{descent}
Let a solution of \eqref{eq:general} have positive height and
\(\deg x\leq\deg y\leq\deg z\).
If \(\deg y<\deg z\), all entries are nonzero and
\begin{equation}\label{eq:degree}
\deg z=\deg A+\deg x+\deg y,\qquad
\lc z=(\lc A)(\lc x)(\lc y).
\end{equation}
Replacing \(z\) by \(Axy-z\) lowers the height. If \(A\) is constant
the new height is positive. If \(\deg y=\deg z\), the possibilities
over an algebraic closure are
\[
\begin{array}{ll}
x=0, & y=\pm iz,\\
x=c\ne0,\quad A,c\ \text{constant},&
Ac=2a,\quad y=az\pm ic,\quad a\in\{1,-1\},
\end{array}
\]
where \(i^2=-1\).
\end{descent}

\begin{proof}
The two roots of \(X^2-AxyX+x^2+y^2\) are \(z\) and \(z'=Axy-z\).
In particular the replacement is an involution and
\begin{equation}\label{eq:vieta}
zz'=x^2+y^2 .
\end{equation}
A zero entry forces the other two degrees to agree. If
\(\deg y<\deg z\), the leading term on the left of
\eqref{eq:general} comes from \(z^2\) alone. Hence
\eqref{eq:degree} holds and the leading terms cancel in \(z'\).
For constant \(A\) we then have \(\deg x=\deg z-\deg y>0\),
so the new height is positive.

Suppose \(\deg y=\deg z=h>0\). If \(x=0\) the first case follows.
Otherwise \(\deg A+\deg x+2h\leq 2h\), so \(A\) and \(x=c\) are
constant. In the factorization of
\[
y^2-Acyz+z^2=-c^2
\]
over the algebraic closure, both linear forms in \(y,z\) are units.
If they were independent, \(y,z\) would be constant. A repeated
factor forces \(Ac=2a\), \(a=\pm1\), and \((y-az)^2=-c^2\).
Conversely each listed configuration satisfies the equation.
\end{proof}

For nonconstant \(A\) the height can drop to zero. This happens
precisely when \(x,y\) are constant, for then \eqref{eq:vieta}
forces \(z'=0\) and \(x^2+y^2=0\). For example, if \(A=t\), the
triple \((1,i,it)\) descends to \((1,i,0)\). Every move preserves
the ideal generated by the entries. Here it is the unit ideal,
and for \((s,is,0)\) it is \((s)\). Thus \((1,i,it)\) cannot
arise from a nonconstant \(s\). When \(A\) is nonconstant and
\(i\in k\), we must allow all \(s\ne0\), including constants, and
take the triples of positive height in the resulting orbits. The
descent lemma shows that this suffices.

\subsection*{Reduction to coefficient one}
In characteristic zero put \(U=Ax,\ V=Ay,\ F=Af\).
Multiplying \eqref{eq:fixed} by \(A^2\) gives
\begin{equation}\label{eq:scaled}
U^2+V^2+F^2=UVF .
\end{equation}
The map adds \(\deg A\) to each finite degree and thus preserves
the inequalities. Cancellation shows that it is injective and
reflects equivalence. Among solutions satisfying the corresponding
degree inequalities, its image is given by \(A\mid U,\ A\mid V\).
We prove unicity for all solutions of \eqref{eq:scaled} with
\(\deg U,\deg V<\deg F\), without any coprimality assumption.

We may work over \(\C\). The coefficients of two solutions and of
\(A,f\) generate a finitely generated extension of \(\Q\).
Send a transcendence basis to algebraically independent complex
numbers and extend the embedding over the remaining finite algebraic
extension. This preserves degrees and reflects equality of polynomials.

Write \(a=\deg U,\ b=\deg V,\ d=\deg F\), with \(a,b<d\).
By \eqref{eq:degree}, \(a,b>0\) and \(a+b=d\). Replacing \(U\) by
\(VF-U\) raises the height to \(d+b\), and replacing \(V\) by
\(UF-V\) raises it to \(d+a\). Only \(F\mapsto UV-F\) lowers it.
Repeating the unique decreasing move ends at a triple in which
two entries have the same maximal degree. By the descent lemma,
up to permutations and changes of two signs, these triples are
\begin{equation}\label{eq:seeds}
(s,is,0),\qquad (s,s+2i,2),
\end{equation}
where \(s\) is nonconstant. In the second case we may make the
constant entry \(2\) by changing two signs, then order the other
entries so that their difference is \(2i\).

\section{Two families of polynomials}\label{sec:trees}

Regard \(s\) in \eqref{eq:seeds} as an indeterminate. In either
triple \((L,R,W)\) assign the indices \(v=(1,0)\), \(w=(0,1)\)
to \(L,R\), respectively. Form \(T=LR-W\) with index \(v+w\).
Continue with either of the following triples and index pairs.
\[
(L,T,R),\ (v,v+w)
\qquad\text{or}\qquad
(T,R,L),\ (v+w,w).
\]
These choices reverse all possible steps of descent. At the outset
only the replacement of the constant entry increases the height.
Thereafter one retains the entry of greatest degree and one of the
other two. We write \(Z_{p,q}\) and \(P_{p,q}\) for the polynomial
\(T\) of index \((p,q)=v+w\) obtained from the first and second
triples of \eqref{eq:seeds}, respectively.

The first step gives \(Z_{1,1}(s)=is^2\) and
\(P_{1,1}(s)=s^2+2is-2\). Retaining \(s\) in the first tree
adds \((1,0)\) to the index at each step, giving
\[
Z_{2,1}(s)=i(s^3-s),\qquad Z_{3,1}(s)=i(s^4-2s^2).
\]

Each operation preserves \(\det(v,w)=1\). Conversely, to locate
a given coprime pair \((p,q)\) with \(p,q>0\), write
\((p,q)=jv+\ell w\). Initially \(j,\ell>0\). If \(j>\ell\) only
the first choice keeps both coordinates positive, replacing them
by \((j-\ell,\ell)\). If \(j<\ell\) the second choice gives
\((j,\ell-j)\). Their sum decreases until \(j=\ell\), when
coprimality gives \(j=\ell=1\). Thus each index occurs exactly
once in each tree and determines \(L,R\).

Adding the coordinates of each index recovers the degree
recursion of \cite{CKV} for constant \(A\). The same addition of
vectors gives the letter counts in the standard factorization of
Christoffel words. Reutenauer \cite[Theorem~1]{Reutenauer} puts
the proper Christoffel words
in bijection with positive integral Markoff triples having distinct
entries. Labb\'e, Lapointe and Steiner \cite{LLS} prove injectivity
on these words for a \(q\)-analogue of the Markoff numbers.
For mutation from three independent variables, Evans, Veselov
and Winn \cite{EVW} describe the Newton polygons of the resulting
Laurent polynomials.

In both trees the index determines the degree,
\(\deg Z_{p,q}=\deg P_{p,q}=p+q\). Indeed, after the first step
the index of \(W\) is \(v-w\) or \(w-v\). Inductively, if \(L,R\) have
degrees \(a,b\) equal to the sums of the coordinates of \(v,w\),
then \(\deg W=|a-b|<a+b\). The initial \(W\) is \(0\) or \(2\),
so in all cases \(\deg T=a+b\).

Interchanging the first two entries in \eqref{eq:seeds} amounts
in the first case to replacing \(s\) by \(is\) and applying the
signs \((+,-,-)\), in the second to replacing \(s\) by \(-s-2i\)
and applying \((-,-,+)\). A change of two signs commutes with
each Vieta involution. Thus we may interchange \(p,q\) by changing
the parameter and the signs. Every solution of \eqref{eq:scaled}
with \(\deg U,\deg V<\deg F\) therefore gives
\begin{equation}\label{eq:presentation}
F=\sigma T(u),\qquad T\in\{Z_{p,q},P_{p,q}\},\quad
p\ge q>0,\quad \gcd(p,q)=1,
\end{equation}
where \(\sigma=\pm1\) and \(u\in\C[t]\setminus\C\).
At the step \(T=LR-W\) the other two entries are, up to equivalence,
\[
(U,V)=(L(u),\sigma R(u)).
\]
Indeed the other choice of signs with product \(\sigma\) negates
both entries. Conversely these formulas give a solution with
\(\deg U,\deg V<\deg F\) for every choice in \eqref{eq:presentation}.
A given \(F\) can occur more than once. For example,
\(Z_{1,1}(t)=-Z_{1,1}(it)=it^2\), and the two pairs differ by
interchange.

\subsection*{Coefficients and reduction modulo \(1+i\)}
For any polynomial \(T\) of degree \(n\ge2\), let \(A_j(T)\)
denote the coefficient of \(s^{n-j}\) in its monic normalization,
\[
M_T(s)=\frac{T(s)}{\lc T}
=s^n+A_1s^{n-1}+A_2s^{n-2}+\cdots,\quad A_j=A_j(T).
\]
We put
\begin{equation}\label{eq:invariants}
B_T=A_2-\tfrac12 A_1^2,\qquad
C_T=A_2-\frac{n-1}{2n}A_1^2=B_T+\frac{A_1^2}{2n}.
\end{equation}
Thus \(B_{TQ}=B_T+B_Q\), while \(C_T\) is the coefficient of
\(s^{n-2}\) in \(M_T(s-A_1/n)\). Both are unchanged on multiplying
\(T\) by a nonzero scalar.

We use the Dickson polynomials of parameter one \cite{LMT}, given by
\[
D_0=2,\qquad D_1=s,\qquad D_{j+1}=sD_j-D_{j-1}\quad(j\ge1).
\]
\begin{lemma}\label[lemma]{lem:coeff}
For \(p\ge q>0\), \(\gcd(p,q)=1\) and \(n=p+q\), we have
\[
\begin{array}{c@{\quad}cccc}
\toprule
T&\lc T&A_1&A_2&C_T\\
\midrule
Z_{p,q}&i^q&0&-(p-q)&-(p-q)\\
P_{p,q}&1&2iq&-(p-q)-2q^2&-(p^2+q^2)/n\\
\bottomrule
\end{array}
\]
In both rows \(M_T\in\G[s]\). In the first row \(M_T\in\Z[s]\)
and \(M_T(-s)=(-1)^nM_T(s)\). In the second row
\(i^{-n}P_{p,q}(iv)\in\Z[v]\). Both \(T\) and \(M_T\) reduce to
\(D_n\) modulo \(\pi=1+i\).
\end{lemma}

\begin{proof}
Leading coefficients multiply at each step. Starting from \(1,i\)
and \(1,1\) gives \(i^q\) and \(1\), respectively. In the first tree
\(W\) is initially zero. Thereafter its second index is congruent to
\(q\) modulo two, since \(v-w\equiv w-v\equiv v+w\pmod2\).
Thus \(W/i^q\) agrees up to sign with its monic normalization.
Induction gives \(M_T\in\Z[s]\) for \(T=Z_{p,q}\), and also
\(M_T(-s)=(-1)^nM_T(s)\) since \(|a-b|\equiv a+b\pmod2\).
For \(T=P_{p,q}\), substitute \(iv\) for \(s\) and divide each
entry of degree \(j\) by \(i^j\). The initial triple becomes
\((v,v+2,2)\), and the same parity relation shows that the
coefficient of the term coming from \(W\) is a sign.

Starting with \(Z_{1,1}=is^2\) and \(P_{1,1}=s^2+2is-2\),
we obtain for \(T=Z\) or \(P\)
\[
T_{p+1,1}=sT_{p,1}-T_{p-1,1}\quad(p\ge1),
\]
with \(Z_{0,1}=is,\ P_{0,1}=s+2i\). The leading coefficient
is constant along each sequence. Thus \(A_1\) is unchanged and
\(A_2\) decreases by one at each step, giving \(B_T=-(p-1)\)
for \(q=1\).

If \(q\ge2\), then \(p>q\). Thus the first step retains \((1,0)\)
and discards \((0,1)\). If \((1,0)\) were still present when we
form \(T\), the determinant condition would give \(q=1\).
Hence \(a=\deg L,\ b=\deg R\) are both at least two, and
\[
\deg(LR)-\deg W=2\min(a,b)\ge4.
\]
Both \(A_1\) and \(B_T\) therefore add under \(T=LR-W\).
Adding the indices gives \(B_T=-(p-q)\) in both cases and
\(A_1=0,2iq\), respectively. Now use \eqref{eq:invariants}.

Finally the recurrence for \(D_j\) gives
\[
D_j(w+w^{-1})=w^j+w^{-j},\qquad
D_aD_b=D_{a+b}+D_{|a-b|}.
\]
Modulo \(\pi\) both triples in \eqref{eq:seeds} reduce to
\((s,s,0)=(D_1,D_1,D_0)\). Since \(\deg W=|a-b|\) after the first
step, the product identity gives \(T\equiv D_{a+b}\) by induction.
The leading coefficients reduce to one.
\end{proof}

\Needspace{7\baselineskip}
\section{Equality of polynomial compositions}\label{sec:compositions}

For each \(T\) in \eqref{eq:presentation} consider the set
\[
\{\,\pm T(u):u\in\C[t]\setminus\C\,\}.
\]
We shall prove that these sets are pairwise disjoint as the family
and index vary. Since the parameter need not be unique, we must
also compare the pairs \((U,V)\) arising from two expressions
\(\sigma T(u)=\tau Q(v)\) for the same \(F\). We work over \(\C\).

For equal outer degrees we compare normalized coefficients
after an affine change of variable. For unequal degrees we use
common left factors and the possible decompositions of \(T,Q\).
This leaves the coprime case for the ramification argument
in \S\ref{sec:ram}.

\subsection{The case of equal degrees}

\begin{proposition}\label[proposition]{prop:equal}
If \(\deg T=\deg Q\), then \(T,Q\) belong to the same family,
have the same index and give equivalent pairs \((U,V)\).
\end{proposition}

\begin{proof}
Put \(n=\deg T=\deg Q\). Then \(\deg u=\deg v=r>0\). Let
\[
\alpha=\frac{\lc v}{\lc u},\qquad
\beta=\frac{\alpha A_1(T)-A_1(Q)}{n}.
\]
The leading terms give \(\alpha^n=\sigma\lc T/(\tau\lc Q)\), a fourth
root of unity. In particular \(|\alpha|=1\). The coefficients of
degrees \(n,n-1\) in \(\sigma T(s)-\tau Q(\alpha s+\beta)\) vanish.
If \(h=v-\alpha u-\beta\) is nonzero of degree \(e<r\), then
\[
\deg\bigl(Q(v)-Q(\alpha u+\beta)\bigr)=(n-1)r+e .
\]
Only \(n(\lc Q)(\alpha u)^{n-1}h\) contributes at that degree.
Each additional power of \(h\) lowers the degree by at least \(r-e\).
On the other hand, cancellation of the two highest coefficients
bounds the degree of the difference by \((n-2)r\).
Hence \(v=\alpha u+\beta\). Substitution by \(u\) is
injective, so
\[
\sigma T(s)=\tau Q(\alpha s+\beta).
\]

Centering the monic polynomials gives
\begin{equation}\label{eq:affine}
C_T=C_Q/\alpha^2.
\end{equation}
Suppose \(n>2\). By \Cref{lem:coeff}, the possible values of
\(|C_T|\) are \(n-2q\) and \(n-2q+2q^2/n\). Each expression is
strictly decreasing for \(0<q\le n/2\). The second is never integral,
since \(\gcd(n,q)=1\) and \(n\nmid 2q^2\). Thus \(|C_T|=|C_Q|\)
determines the same polynomial \(T=Q\). As \(C_T\ne0\),
\eqref{eq:affine} gives \(\alpha^2=1\).

If \(\alpha=1\), then \(\beta=0\) and \(\sigma=\tau\).
Suppose \(\alpha=-1\). For \(T=Z_{p,q}\) we have \(\beta=0\)
and \(\tau=\sigma(-1)^n\). Writing \(j=\deg L,\ \ell=\deg R\),
we obtain by parity and \(j+\ell=n\)
\[
(L(-u),\tau R(-u))=(-1)^j(L(u),\sigma R(u)).
\]
For \(T=P_{p,q}\) we would have \(\beta=-4iq/n\).
Setting \(s=0\) gives \(P_{p,q}(\beta)=\pm P_{p,q}(0)\).
Since \(P_{p,q}\) is monic, \(\beta\in\Q(i)\) is integral over
\(\G\), hence belongs to \(\G\). Thus \(n\mid4q\) and \(n\mid4\).
Only \((p,q)=(3,1)\) remains. The recurrence gives
\[
P_{3,1}(s-i/2)=s^4-\tfrac52s^2-is+\tfrac{13}{16}.
\]
The sign is unchanged in even degree, and the linear term excludes
reflection.

For \(n=2\) the possibilities are \(\sigma iu^2\) and
\(\sigma(w^2-1)\), with \(w=u+i\) in the latter case.
The critical values of the two quadratics are \(0\) and
\(-\sigma\), respectively. An affine change of variable preserves
the critical value, so the two quadratics cannot be interchanged.
For the first form, equal signs give parameters differing by at most
a sign. Opposite signs give \(u\mapsto\pm iu\) and transform
\((u,\sigma iu)\) into \(\pm(iu,\sigma u)\), an exchange up to joint
negation. For the second form the sign is determined. Replacing
\(w\) by \(-w\) sends \((w-i,\sigma(w+i))\) to \(-\sigma\) times its
exchange.
\end{proof}

\subsection{Common left factors}

In a decomposition \(M=H\circ B\) we call \(H\) the left factor
and \(B\) the right factor. The decomposition is proper if both
degrees exceed one. Engstrom \cite{Engstrom} and Tortrat
\cite{Tortrat} reduce \(P\circ u=Q\circ v\) by common left and
right factors. When \(\gcd(\deg P,\deg Q)=\gcd(\deg u,\deg v)=1\),
Ritt's second theorem \cite{Ritt} implies that, up to affine changes,
one of \(P,Q\) is a power map or both are Chebyshev polynomials.
See Pakovich \cite[Theorems~2.1 and~2.4]{Pakovich} for precise
statements. We give a short proof of the part of the reduction
we need.

\begin{lemma}\label[lemma]{lem:left}
Let \(P,Q,u,v\) be nonconstant complex polynomials and suppose
\(P(u)=Q(v)=W\). If \(n=\deg P\), \(m=\deg Q\) and
\(g=\gcd(n,m)\), then
\[
P=H\circ B,\qquad Q=H\circ C,\qquad \deg H=g
\]
for some \(H,B,C\in\C[s]\).
\end{lemma}

\begin{proof}
Write \(N=\deg W\) and denote the polynomial part of a Laurent
series at infinity, including its constant term, by
\(\partp{\ \cdot\ }\). Choose \(c^g=\lc W\). Since \(g\mid N\),
\[
c\,t^{N/g}\sum_{j\ge0}\binom{1/g}{j}
\left(\frac{W}{(\lc W)t^N}-1\right)^j
\]
is a \(g\)-th root of \(W\) in \(\C((t^{-1}))\). Successive
comparison of coefficients shows that it is the unique root with
this leading term. Let \(L\) be its polynomial part.

Take the Laurent root \(P(s)^{1/g}\) with leading coefficient
\(c/(\lc u)^{n/g}\). Its \(g\)-th power has leading coefficient
\(\lc P\), and substitution of \(u\) gives the chosen root of \(W\).
Every \(u^{-j}\) with \(j>0\) has strictly negative degree at infinity.
Consequently \(L=B(u)\), where \(B=\partp{P(s)^{1/g}}\). Choosing
the leading coefficient \(c/(\lc v)^{m/g}\) on the other side gives
\(L=C(v)\) in the same way.

The degree of \(L\) is the least common multiple of the inner degrees,
\[
\deg L=N/g=\lcm(N/n,N/m)=\lcm(\deg u,\deg v).
\]
If \(J\in\C[u]\cap\C[v]\) is nonconstant, then both
\(\deg u\) and \(\deg v\) divide \(\deg J\). Thus \(\deg L\mid\deg J\).
Subtract a multiple of \(L^{\deg J/\deg L}\) to cancel the leading
term of \(J\). The difference still lies in the intersection, so
induction on the degree gives
\[
\C[u]\cap\C[v]=\C[L].
\]
In particular \(W=H(L)\) with \(\deg H=g\). Canceling each nonconstant
substitution gives the two stated identities.
\end{proof}

The construction also gives a generator of \(\C[u]\cap\C[v]\)
of degree \(\lcm(\deg u,\deg v)\) whenever this intersection
contains a nonconstant polynomial. For the general theory of
common composites see Beals, Wetherell and Zieve \cite{BWZ}.

\subsection{Decompositions of \(Z_{p,q}\) and \(P_{p,q}\)}

\begin{lemma}\label[lemma]{lem:decomp}
Let \(p\ge q>0\) be coprime. Then \(P_{p,q}\) is indecomposable
over \(\C\), as is \(Z_{p,q}\) if \(p+q\) is odd. In every proper
decomposition of \(Z_{p,q}\) the right factor has degree two.
Consequently the only polynomials \(\sigma T\) in
\eqref{eq:presentation} admitting a proper decomposition with a
quadratic left factor are
\[
\pm Z_{3,1}=\pm i(s^4-2s^2).
\]
\end{lemma}

\begin{proof}
Let \(T\) be either polynomial. Write \(M=M_T=H(B)\) with
\(k=\deg H>1,\ d=\deg B>1\) and \(n=kd\). An affine change of the
intermediate variable makes \(B\) monic with \(B(0)=0\). Then \(H\)
is monic. Put \(B=s^d+b_1s^{d-1}+\cdots+b_{d-1}s\).
For \(1\le j<d\) only \(B^k\) contributes to the coefficient of
\(s^{n-j}\) in \(H(B)\). This coefficient is \(kb_j\) plus a
polynomial in the preceding \(b_l\). Hence \(B\in\Q(i)[s]\).
Moreover \(B\mid M-M(0)\), so every root of \(B\) is integral over
\(\G\). Its coefficients are integral as well. Since \(\G\) is
integrally closed in \(\Q(i)\), we obtain \(B\in\G[s]\).
Subtracting leading multiples of successive powers of the monic
polynomial \(B\) now gives \(H\in\G[s]\).

For \(T=P_{p,q}\) we have \(kb_1=2iq\). Since \(k\mid n\) and
\(\gcd(q,n)=1\), this forces \(k=2\), \(q\) odd and \(b_1=iq\).
Write
\[
M=B^2+\lambda B+c .
\]
In this section and the next, a tilde denotes reduction modulo
\(\pi=1+i\). By \Cref{lem:coeff},
\(\tilde M=\tilde D_{2d}=\tilde D_d^{\,2}\), the last
identity following from \(D_{2d}=D_d^2-2\).
If \(\tilde\lambda=0\), then \(\tilde B-\tilde D_d\) is constant,
which contradicts \(\tilde b_1\ne0\) since \(D_d\) has parity \(d\)
and \(d-1>0\). If \(\tilde\lambda\ne0\), differentiation gives
\(\tilde B'=0\). This is impossible in characteristic two since the
two leading powers of \(\tilde B\) are consecutive and have nonzero
coefficients.

For \(T=Z_{p,q}\) we have \(b_1=0\). If \(d>2\), only \(B^k\)
contributes in degree \(n-2\), so \(kb_2=-(p-q)\). Since
\[
\gcd(n,p-q)=\gcd(n,2q)\mid2,
\]
we again have \(k=2\), \(q\) odd and now \(b_2=-(d-q)\). Write
\(M=B^2+\lambda B+c\) as before. If \(\tilde\lambda=0\), comparison
with \(\tilde D_d\) in degree \(d-2>0\) gives
\(b_2\equiv-d\pmod{1+i}\). Indeed the coefficient of \(s^{d-2}\)
in \(D_d\) is \(-d\) by the recurrence starting at \(D_2=s^2-2\).
This contradicts the oddness of \(q\).

If \(\tilde\lambda\ne0\), then \(\tilde B'=0\) forces \(d\) even.
In characteristic zero, evenness of \(M\) gives
\[
(B(-s)-B(s))(B(-s)+B(s)+\lambda)=0.
\]
The second factor has leading coefficient two. Thus \(B=J(s^2)\)
and \(M=S(s^2)\), with \(S=J^2+\lambda J+c\). Since
\(\tilde D_d(s)^2=\tilde D_d(s^2)\) over \(\FF_2\), we have
\(\tilde S=\tilde D_d\). Its derivative vanishes by even parity.
Differentiating the expression for \(\tilde S\) yields \(\tilde J'=0\),
although the two leading coefficients of \(\tilde J\) are
\(1,\widetilde{-(d-q)}\), both nonzero. This excludes \(d>2\).

If \(d=2\), then \(B=s^2\). Conversely, \(Z_{p,q}\) is a
polynomial in \(s^2\) whenever \(p+q\) is even. If \(\deg H=2\)
as well, then \(n=4\), so \((p,q)=(3,1)\). The recurrence gives
the asserted formula.
\end{proof}

\subsection{Unequal degrees with a common divisor}

\begin{lemma}\label[lemma]{lem:eval}
For every pair of coprime positive integers \(p,q\), the polynomial
\(P_{p,q}\) has no root in \(2i\Z\).
\end{lemma}

\begin{proof}
At \(s=2ij\), the first step from \((s,s+2i,2)\) gives
\[
\bigl(2ij,2i(j+1),-4j(j+1)-2\bigr).
\]
If \(j\ne0,-1\), all three absolute values are at least two,
and the last is the largest. If it is \(M\), the next polynomial
has absolute value at least \(2M-M=M\). This proves the assertion
by induction. For \(j=0,-1\) one of the first two entries is zero,
and the other two have absolute value two. As long as the zero is
retained, each step negates one of these entries. Replacing the
zero gives an entry of absolute value four, and the preceding
induction applies.
\end{proof}

\begin{proposition}\label[proposition]{prop:common}
If two expressions \eqref{eq:presentation} for \(F\) have
\(\deg T_1=n>\deg T_2=m\), then \(\gcd(m,n)=1\).
\end{proposition}

\begin{proof}
Suppose \(g=\gcd(m,n)>1\). By \Cref{lem:left} the polynomials
\(\sigma_1T_1,\sigma_2T_2\) have a common left factor of degree
\(g\). If \(g<m\), both decompositions are proper. By
\Cref{lem:decomp}, \(n/g=m/g=2\), a contradiction. Thus \(g=m\),
and the right factor of \(\sigma_2T_2\) is affine. Inverting it
and applying \Cref{lem:decomp} again, we get
\[
\sigma_1 Z_{p,q}=\sigma_2 T_2\circ B,\qquad
n=p+q=2m,\qquad \deg B=2 .
\]
The coefficient of \(s^{2m-1}\) on the left is zero. Hence \(B\)
has no linear term, say \(B(s)=\alpha s^2+\beta\).

For \(m=2\) the left side as a polynomial in \(w=s^2\) is
\(\pm i((w-1)^2-1)\), with critical value \(\mp i\). The right
side has critical value \(0\) or \(\pm1\), a contradiction.

Let \(m\ge3\). Write \(M_{Z_{p,q}}(s)=S(s^2)\) and \(Q=M_{T_2}\).
Comparison of leading coefficients gives \(|\alpha|=1\).
After dividing by the leading coefficients we obtain
\begin{equation}\label{eq:quadratic}
S(w)=\alpha^{-m}Q(\alpha w+\beta),\qquad
-(p-q)\alpha=m\beta+A_1(Q),\quad p+q=2m.
\end{equation}
Since \(S\in\Z[w]\), its centered coefficient is real. By the first
identity in \eqref{eq:quadratic} it equals \(C_Q/\alpha^2\), where
\(C_Q\) is real and nonzero. Hence \(\alpha\in\{\pm1,\pm i\}\).

All the \(Z_{p,q}\) vanish at zero, so \(Q(\beta)=0\).
Equation~\eqref{eq:quadratic} gives \(\beta\in\Q(i)\), hence
\(\beta\in\G\) by monicity. If \(T_2=Z_{p',q'}\), then \(A_1(Q)=0\),
so \(m\mid p-q=2(m-q)\). This contradicts \(m>2\) and
\(\gcd(m,q)=1\).

If \(T_2=P_{p',q'}\), then \(A_1(Q)=2iq'\). As \(p+q=2m\)
and \(\gcd(p,q)=1\), \(q\) is odd. The original leading
coefficients give \(\alpha^m=\pm i\). Thus \(m\) is odd and
\(\alpha=\pm i\). Now \eqref{eq:quadratic} gives \(m\beta\in2i\Z\).
Since \(\beta\in\G\) and \(m\) is odd, \(\beta\in2i\Z\), contrary
to \Cref{lem:eval}.
\end{proof}

\section{Ramification}\label{sec:ram}

For a nonconstant \(P\in\C[s]\) write \(e_P(a)\) for the multiplicity
of \(a\) as a root of \(P(s)-P(a)\), and set
\[
s_P(c)=\#\{a\in\C:P(a)=c,\ e_P(a)=1\}.
\]
We consider only finite fibers. The points with \(e_P(a)>1\) are
the critical points, and their images the critical values.
Writing \(\ord_a\) for the order of vanishing at \(a\), we have
\(\ord_a P'=e_P(a)-1\), whence
\begin{equation}\label{eq:derivative}
\sum_{a\in\C}(e_P(a)-1)=\deg P-1 .
\end{equation}

\subsection{Polynomials of odd degree}

\begin{lemma}\label[lemma]{lem:odd}
Let \(P=\sigma T\) be as in \eqref{eq:presentation}, of odd degree
\(n\ge3\).
Every finite fiber has a simple point, and every finite multiplicity
is at most two. Moreover
\[
s_P(0)>1,\qquad s_P(1)=s_P(-1)=n .
\]
\end{lemma}

\begin{proof}
By \Cref{lem:coeff} the reduction of \(P\) modulo \(\pi=1+i\) is
\(\tilde D_n\). Over \(\overline{\FF}_2\), parity gives
\(\tilde D_n=sL(s)^2\), so \(\tilde D_n'=L^2\) and all nonzero
fibers are simple. For the zero fiber we have
\[
\tilde D_n(w+w^{-1})=w^{-n}(w^n-1)^2.
\]
The \(n\)-th roots of unity are distinct since \(n\) is odd. The map
\(w\mapsto w+w^{-1}\) identifies inverse pairs and is unramified at
these roots except at \(1\), where \(w+w^{-1}=(w-1)^2/w\) has order
two. Multiplication of local indices therefore gives one simple zero
at \(s=0\) and \((n-1)/2\) distinct double zeros for \(\tilde D_n\).

It suffices now to consider a critical value \(c\) of \(P\).
Since \(P\) has algebraic coefficients, its critical points
and values are algebraic. Choose a number field containing \(i\),
a critical point over \(c\) and all roots of \(P-c\).
At a prime over \(\pi\), the leading coefficient of \(P'\) is a
unit since \(n\) is odd. Hence the critical point and its value
\(c\) are integral there. So are all roots of \(P-c\), since
\(\lc P\) is a unit. In the reduction
of the linear factorization, roots may coalesce and their
multiplicities then add. Thus each simple root after reduction
comes from a simple root, and no multiplicity before reduction
exceeds two. Since \(1,-1\) both reduce to a nonzero value, their
fibers consist entirely of simple points.

Suppose now that the fiber over zero has just one simple point.
Then \(M_T=(s-b)B(s)^2\) with \(B\) monic. For \(T=Z_{p,q}\)
parity forces \(b=0\), since the multiplicity at zero is odd
and at most two. By unique factorization, \(B\in\Z[s]\).
The coefficient of \(s^{\deg B-1}\) in \(B\) vanishes since
\(A_1=0\). Hence the
coefficient of \(s^{n-3}\) in \(B^2\) is even, also when
\(\deg B=1\). But this coefficient is \(-(p-q)\), an odd integer.

For \(T=P_{p,q}\) consider the monic integral polynomial
\(i^{-n}P_{p,q}(iv)\). Its unique simple root \(b'\) is rational since
every conjugate is also a simple root. Hence \(b'\in\Z\), and the
polynomial is \((v-b')J(v)^2\) with \(J\in\Z[v]\) monic. Its
subleading coefficient gives \(2q=2J_1-b'\), where \(J_1\) is the
subleading coefficient of \(J\). Thus \(b'\) is even, contrary to
\Cref{lem:eval}.
\end{proof}

\subsection{Ramification of a common parametrization}

The outer degrees are now coprime. The inner degrees may have
a common divisor.

\begin{lemma}\label[lemma]{lem:ram}
Let \(P(u)=Q(v)\) for nonconstant complex polynomials \(P,Q,u,v\).
Suppose that \(n=\deg P>1\) and \(m=\deg Q>1\) are coprime and
that \(s_P(c)\ge1\) for all \(c\in\C\). Then \(s_P(c)=1\)
at each critical value \(c\) of \(Q\). More precisely, if
\(e_Q(b)>1\), \(P(a)=Q(b)\) and \(e_P(a)>1\), then
\(e_Q(b)\mid e_P(a)\). In particular, if \(e_P\le2\) at finite
points, the same holds for \(Q\).
\end{lemma}

\begin{proof}
Since \(n,m\) are coprime and \(n\deg u=m\deg v\), write
\(\deg u=mk,\ \deg v=nk\) with \(k\) a positive integer.
We first show that for every \(a,b\) such that \(P(a)=Q(b)\),
\begin{equation}\label{eq:local}
\sum_{\substack{u(t)=a\\ v(t)=b}} e_v(t)=k e_P(a).
\end{equation}

For a polynomial \(h\) of degree \(l>0\), the ring \(\C[t]\) is free
over \(\C[h]\) on \(1,t,\ldots,t^{l-1}\). Indeed, leading-term
subtraction gives spanning, and the degrees of the monomials
\(h^jt^r\) with \(j\ge0,\ 0\le r<l\) are distinct. Passing to
fraction fields gives \([\C(t):\C(h)]=l\).
Put \(E=\C(u,v)\) and \(d_0=[\C(t):E]\). Then \(d_0\) divides
\(\gcd(mk,nk)=k\). Since \(u\) satisfies \(P(X)-Q(v)=0\) over
\(\C(v)\), the tower law gives
\[
nk=d_0[E:\C(v)]\le d_0 n .
\]
It follows that \(d_0=k\) and the monic minimal polynomial of \(u\)
over \(\C(v)\) is \((P(X)-Q(v))/\lc P\).

Consider multiplication by \(u\) on the free \(\C[v]\)-module
\(\C[t]\). Its characteristic polynomial is
\[
\left(\frac{P(X)-Q(v)}{\lc P}\right)^k .
\]
Indeed, over \(\C(v)\) an \(E\)-basis of \(\C(t)\) gives \(k\) copies
of multiplication by \(u\) on \(E\), each with the indicated minimal
polynomial as characteristic polynomial. Both sides have coefficients
in \(\C[v]\). Specializing at \(v=b\) gives the characteristic
polynomial on \(\C[t]/(v(t)-b)\). By the Chinese remainder theorem
this algebra is a product of local factors indexed by the roots
\(t_0\) of \(v-b\). In the basis of powers of \(t-t_0\) on the
corresponding factor, the matrix is triangular with \(u(t_0)\)
repeated \(e_v(t_0)\) times on the diagonal. Comparing the exponent
of \(X-a\) proves \eqref{eq:local}.

Fix a pair \(P(a)=Q(b)\) and write \(e=e_P(a)\), \(r=e_Q(b)\).
At each point counted in \eqref{eq:local} we have
\[
e\,e_u(t)=r\,e_v(t).
\]
Consequently \(e_v(t)\) is divisible by \(e/\gcd(e,r)\), so there
are at most \(k\gcd(e,r)\) distinct points in the sum.
Also \(\sum e_u(t)=kr\) on this set. Its contribution to the
degree of \(u'\) is therefore at least \(k(r-\gcd(e,r))\).

Distinct pairs \((a,b)\) give disjoint sets of points, even when
two critical points of \(Q\) have the same image.

Put \(r_b=e_Q(b)\). Summing over the critical points \(b\) of
\(Q\) and all \(a\) above \(Q(b)\) gives
\begin{equation}\label{eq:budget}
\begin{aligned}
m-1&\ \ge\sum_{b:\,r_b>1}\ \sum_{a:\,P(a)=Q(b)}
\bigl(r_b-\gcd(e_P(a),r_b)\bigr)\\
&\ \ge\sum_{b:\,r_b>1}(r_b-1)s_P(Q(b))\ \ge\ m-1 .
\end{aligned}
\end{equation}
For the first inequality, \(k\) times the double sum is at most
\(\deg u'=mk-1\). The sum is integral, hence at most \(m-1\).
The second inequality retains only the simple points of \(P\),
each contributing \(r_b-1\). The last uses \(s_P(Q(b))\ge1\)
and \(\sum_{b:r_b>1}(r_b-1)=m-1\) by \eqref{eq:derivative} for \(Q\).

The two ends agree, so every inequality is an equality.
Since \(r_b-1>0\) for every critical point \(b\), equality in the
last step forces \(s_P(Q(b))=1\) for each such \(b\).
Each omitted summand in the second step is nonnegative, hence
zero. Thus \(\gcd(e_P(a),r_b)=r_b\), or \(r_b\mid e_P(a)\),
at every nonsimple point in that fiber. If all indices of \(P\)
are at most two, the fiber contains a double point since \(n>1\).
Then \(r_b=2\).
\end{proof}

The first double sum \(S\) in \eqref{eq:budget} also occurs in
the relative Riemann--Hurwitz formula of Ding and Zieve \cite{DZ}.
Indeed, the minimal polynomial calculation shows that
\(P(X)-Q(Y)\) is irreducible. Its function field \(E\subseteq\C(t)\)
is rational by L\"uroth's theorem. Applied to \(Q(Y)=P(X)\), their
formula gives \(-2=-m-\gcd(m,n)+S\), hence \(S=m-1\).

\subsection{Fibers with exactly one simple point}

\begin{lemma}\label[lemma]{lem:exceptional}
If \(P=\sigma T\) in \eqref{eq:presentation} has odd degree
\(n\ge5\), then at most one finite fiber of \(P\) contains
exactly one simple point.
\end{lemma}

\begin{proof}
Scaling the values and translating the variable preserve multiplicities. Put
\[
M=M_T(s-A_1/n)=s^n+c_2s^{n-2}+c_3s^{n-3}+c_4s^{n-4}+\cdots .
\]
Suppose \(M-a,M-b\), with \(a\ne b\), each have one simple root,
say \(u_0,v_0\). By \Cref{lem:odd} each has \((n-1)/2\) double roots.
The fibers are disjoint, so these give \(n-1\) distinct simple
zeros of \(M'\), accounting for its full degree. Put
\(R=(s-u_0)(s-v_0)\). The product \((M-a)(M-b)\) and \(R(M')^2\)
now have the same zeros with the same multiplicities. Comparing
leading coefficients gives
\begin{equation}\label{eq:two}
(M-a)(M-b)=\frac{R(M')^2}{n^2}.
\end{equation}
Differentiating and canceling \(2M'\) gives
\begin{equation}\label{eq:ode}
RM''+\tfrac12R'M'=n^2\left(M-\frac{a+b}{2}\right).
\end{equation}

Write \(R=s^2+\rho s+h\). The coefficient of \(s^{n-1}\) on the
left of \eqref{eq:ode} is \(\rho n(n-\tfrac12)\), so \(\rho=0\).
Since \(s^2\partial_s^2+s\partial_s\) multiplies \(s^l\) by \(l^2\),
putting \(c_0=1,\ c_1=0\) gives
\[
j(2n-j)c_j=h(n-j+2)(n-j+1)c_{j-2}\qquad(2\le j<n).
\]
Since \(n\ge5\), we may take \(j=2,3,4\). Eliminating \(h\) in the last relation gives
\begin{equation}\label{eq:compare}
4c_2=nh,\qquad c_3=0,\qquad
2nc_4=(n-3)c_2^2 .
\end{equation}

For \(T=Z_{p,q}\) no translation was needed, so \(c_4\in\Z\)
and \(c_2=-(p-q)\) is coprime to odd \(n\). The last equation in
\eqref{eq:compare} would give \(n\mid3\).

For \(T=P_{p,q}\), expansion of \(M_T(s-A_1/n)\) in degree \(n-3\) gives
\[
0=3n^2c_3=3n^2A_3-3n(n-2)A_1A_2+(n-1)(n-2)A_1^3 .
\]
Since \(A_j\in\G\), reduction modulo \(n\) gives \(n\mid2(2iq)^3\),
impossible for odd \(n\) coprime to \(q\).
\end{proof}

\begin{proof}[Proof of \Cref{thm:main}]
By \S\ref{sec:descent} and \S\ref{sec:trees} it suffices to
compare two expressions \(F=P(u)=Q(v)\), where \(P,Q\) are of the
form \(\sigma T\) in \eqref{eq:presentation}. Suppose that their
degrees \(n=\deg P\) and \(m=\deg Q\) differ. They are coprime by
\Cref{prop:common}. Choose \(n\) odd, taking \(n>m\) if both
are odd. By \Cref{lem:odd,lem:ram}, each critical value of \(Q\)
has just one simple preimage under \(P\), and every finite
ramification index of \(Q\) is at most two.

If \(m=2\) its critical value is \(0\) or \(\pm1\), all excluded by
\Cref{lem:odd}. If \(m>2\), any one fiber of \(Q\) accounts for at
most \(\lfloor m/2\rfloor<m-1\) zeros of \(Q'\). Thus \(Q\) has at
least two finite critical values. By \Cref{lem:exceptional} we must
have \(n=3\), and \(m\) is even by the choice of \(n\).

A cubic has at most two finite critical values. Since a cubic fiber
with just one simple point contains a double point, \(Q\) has exactly
two critical values, say \(c_1,c_2\). All of its \(m-1\) finite
critical points have index two. Therefore
\[
s_Q(c_1)+s_Q(c_2)=2m-2(m-1)=2 .
\]
Both counts are even. One is zero, so \(Q-c_j\) is a nonzero
constant times a square for some \(j\). This is a proper decomposition
with quadratic left factor, since \(m/2>1\). By \Cref{lem:decomp},
\(Q=\pm i(s^4-2s^2)\), which has critical value zero. The two possible
cubics, up to nonzero scalar multiples, are
\[
s(s-1)(s+1),\qquad (s+i)(s^2+is-2).
\]
The quadratic in the second expression has discriminant \(7\) and
does not vanish at \(-i\). Thus \(s_P(0)=3\) in either case,
contradicting \Cref{lem:ram}.

In the two presentations obtained by Vieta descent,
\Cref{prop:common} excludes unequal degrees with a common divisor
greater than one, and the ramification argument excludes coprime
degrees. Thus \(\deg P=\deg Q\). By \Cref{prop:equal}, \(F\)
determines the family and the index in \eqref{eq:presentation},
and the two pairs are equivalent. This equivalence holds over
\(\overline{k}\) by injectivity of the embedding in
\S\ref{sec:descent}. Canceling \(A\) proves the theorem.
\end{proof}

\begin{corollary}\label[corollary]{cor:multi}
\Cref{thm:main} holds in \(k[t_1,\ldots,t_l]\) for total degree or
for degree defined by any fixed positive integer weights.
\end{corollary}

\begin{proof}
For weights \(w_j\), substitute \(t_j=a_jT^{w_j}\), where the
\(a_j\) are algebraically independent over the field of coefficients.
Distinct monomials of the same weight give distinct monomials
in the \(a_j\). The substitution is therefore injective and takes
weighted degree to degree in \(T\). Apply \Cref{thm:main} over the
extended field and use injectivity.
\end{proof}

\section{Existence of solutions}\label{sec:exist}

Throughout \S\S\ref{sec:exist}--\ref{sec:pic} we take \(A=3\)
and let \(k\) have characteristic zero and contain \(i\). Put
\[
U=3x,\quad V=3y,\quad F=3f,\quad d=\deg F=\deg f>0 .
\]
By \Cref{thm:main} the number \(N_k(f)\) of classes of solutions of
\eqref{eq:fixed} over \(k[t]\) is zero or one.

\Needspace{7\baselineskip}
\subsection{Leading coefficients}

\begin{proposition}\label[proposition]{prop:recover}
Let \(\tau(d)\) be the number of positive divisors of \(d\).
To decide whether \eqref{eq:fixed} has a solution in \(k[t]\),
it suffices to test at most \(2(\tau(d)-1)\) substitutions in
\eqref{eq:presentation}. The calculation uses polynomial arithmetic
and square roots in \(k\) and requires no factorization of \(F\)
or \(F\pm2\).
\end{proposition}

For each divisor \(n>1\) of \(d\), set \(r=d/n\), take the polynomial
part \(B_n\) of the monic Laurent root in \eqref{eq:extract} and
extract \(h_n\). To restrict \(T\), use \eqref{eq:filter} for \(n>2\)
and the remainder \(F-LB_2^2\) for \(n=2\), where \(L=\lc F\).
Determine the possible \(c=\lc u\) and signs \(\sigma\) by taking
square roots in \(k\) and comparing leading coefficients.
For each candidate verify the full identity \(F=\sigma T(u)\).

\begin{proof}
With the notation above, put
\begin{equation}\label{eq:extract}
B_n=\partp{(F/L)^{1/n}},\qquad
h_n=[t^{(n-2)r}]\bigl(F/L-B_n^n\bigr).
\end{equation}
Take the monic Laurent root. As in \Cref{lem:left},
\(\partp{\ \cdot\ }\) denotes the polynomial part at infinity.
We write \([t^j]\) for coefficient extraction. Comparing the coefficients of
\(t^{d-1},\ldots,t^{d-r}\) in \(B_n^n\) and \(F/L\) determines
\(B_n\) successively, since each new coefficient occurs with
multiplier \(n\).

If \(F=\sigma T(u)\) with \(\deg T=n\), put \(c=\lc u\),
\(\ell=\lc T\) and \(a_1=A_1(T)\). The expansion
\[
M_T(s)^{1/n}=s+a_1/n+O(s^{-1})
\]
and the definition of \(C_T\) give
\begin{equation}\label{eq:recover}
B_n=(u+a_1/n)/c,\qquad L=\sigma\ell c^n,\qquad h_n=C_T/c^2 .
\end{equation}
Indeed \(u=cB_n-a_1/n\) makes the coefficient of \(B_n^{n-1}\)
in \(M_T(u)\) vanish. In \(M_T(u)/c^n\) the coefficient of
\(B_n^{n-2}\) is then \(C_T/c^2\).

For \(n>2\) we must have \(h_n\ne0\). Since \(\ell^4=1\), we
also need
\begin{equation}\label{eq:filter}
C_T^{2n}=h_n^{2n}L^4 .
\end{equation}
For fixed \(n>2\) the values of \(C_T\) are distinct negative
rational numbers by the proof of \Cref{prop:equal}. Thus at most
one \(T\) satisfies \eqref{eq:filter}. For each \(c\in k\) with
\(c^2=C_T/h_n\), check that \(\sigma=L/(\ell c^n)\) is a sign
and that
\[
F=\sigma T(cB_n-a_1/n).
\]
The last equality must be checked in full, since
\eqref{eq:filter} imposes no condition on the lower coefficients.

For \(n=2\), \(F-LB_2^2\) must vanish for \(Z_{1,1}\) and equal
\(-\sigma\) for \(P_{1,1}\). In the former case we may take
\(\sigma=1\), since replacing \(u\) by \(iu\) changes the sign
of \(Z_{1,1}(u)\). In either case solve \(c^2=L/(\sigma\ell)\)
in \(k\) and check the same identity.

Each successful substitution gives \(U,V\) by \S\ref{sec:trees},
hence \(x=U/3,\ y=V/3\), up to order. Conversely, since \(i\in k\),
the descent and the changes of parameter in \S\ref{sec:trees}
are defined over \(k\). Every solution over \(k\) therefore occurs
up to equivalence. There are at most two substitutions for each
divisor \(n>1\) of \(d\).
\end{proof}

\Needspace{9\baselineskip}
In the next corollary, \(c\) is the leading coefficient of the
parameter in a presentation of a solution over \(\overline k\).

\begin{corollary}\label[corollary]{cor:field}
If \eqref{eq:fixed} has a solution over \(\overline k\), it has
one over an extension of \(k\) of degree at most two. A solution
exists over \(k\) if and only if \(c^2\) in \eqref{eq:recover} is
a square in \(k\). An extension can be necessary only when
\(T=P_{1,1}\) or \(T=Z_{p,q}\) with \(p+q\) even.
\end{corollary}

\begin{proof}
Equation~\eqref{eq:recover} gives \(c^2\in k^\times\), using
the leading coefficient when \(n=2\). For \(Z_{1,1}\), changing
the sign of \(\sigma\) multiplies \(c^2\) by the square \(-1\).
Since \(u=cB_n-a_1/n\), both entries belong to \(k(c)[t]\).

Suppose \(c\notin k\). Conjugation over \(k\) sends \(u\) to
\(-u-2a_1/n\) and fixes \(F,\sigma\). The leading term forces
\(n\) even. For \(T=P_{p,q}\) with \(n>2\), the proof of
\Cref{prop:equal} excludes this reflection. For \(P_{1,1}\) neither
of \(cB_2\pm i\) is fixed. For \(Z_{p,q}\) return to the
polynomials \(L,R\) of \S\ref{sec:trees}. Their degrees are
coprime, since their row is \((1,1)\) times the matrix with
columns \(v,w\) of determinant one. Their sum is even, so both
are odd. Hence \(L(u),R(u)\) both change sign. In either case the
pair is not defined over \(k\), and the same holds for every
equivalent pair. Now apply \Cref{thm:main}.
\end{proof}

\subsection{Congruences modulo \(F-2\) and \(F+2\)}

For an integral Markoff triple with largest entry \(c\),
Baragar \cite{Baragar} proved unicity, in particular, when one
of \(3c\pm2\) is prime or four times a prime. Zhang
\cite[Theorem~2]{Zhang} proved it when one of these integers
is \(p^e,4p^e\) or \(8p^e\), with \(p\) prime and \(e\ge1\).
The identities \((x\mp y)^2+c^2=(3c\mp2)xy\) used in this
argument give an existence test over \(k[t]\). The degree
bound selects one representative of each residue class.

Write \(\omega(G)\) for the number of distinct prime factors of
\(G\) in \(k[t]\). For a monic irreducible \(p\) and \(e\ge1\),
\(p^e\parallel G\) means \(p^e\mid G\) and \(p^{e+1}\nmid G\).
\begin{proposition}\label[proposition]{prop:crt}
For each \(p^e\parallel F-2\) choose \(B\equiv\pm2i\bmod p^e\),
up to reversing all signs. Take the unique \(B\) of degree \(<d\)
with these residues and put
\[
H=\frac{B^2+F^2}{F-2},\qquad L=B^2+4H .
\]
The choices for which \(L=C^2\) in \(k[t]\) and
\(\deg(C\pm B)<d\) correspond bijectively to the classes counted
by \(N_k(f)\). The corresponding pair is
\[
(x,y)=\bigl((C+B)/6,(C-B)/6\bigr)
\]
up to ordering. In particular,
\[
N_k(f)\le 2^{\min\{\omega(F-2),\omega(F+2)\}-1}.
\]
\end{proposition}

\begin{proof}
Given a solution of \eqref{eq:fixed}, put \(B=U-V\),
\(C=U+V\) and \(H=UV\). Then
\begin{equation}\label{eq:residue}
B^2=(F-2)H-F^2,\qquad C^2=(F+2)H-F^2 .
\end{equation}
For \(p^e\parallel F-2\) we have \(p^e\mid(B-2i)(B+2i)\).
The two factors differ by a unit, so \(p^e\) divides one of them.
The Chinese remainder theorem now determines \(B\) uniquely
under the condition \(\deg B<d\).

Conversely, \(B^2\equiv-4\) and \(F^2\equiv4\pmod{F-2}\), so
\(H\in k[t]\). If \(C^2=B^2+4H\), the polynomials
\(U=(C+B)/2,\ V=(C-B)/2\) have product \(H\). The first identity
in \eqref{eq:residue} now gives \eqref{eq:scaled}, and the degree
bounds give \eqref{eq:fixed} after division by three and ordering.
Negating \(B\) interchanges the entries. Negating \(C\) interchanges
and negates them. These operations generate exactly the given
equivalence.

Starting instead with \(C\) modulo each \(p^e\parallel F+2\) gives
\(H=(C^2+F^2)/(F+2)\) and \(B^2=C^2-4H\). The two tests allow
\(2^{\omega(F\mp2)-1}\) choices respectively.
\end{proof}

In particular, if either \(F-2\) or \(F+2\) is a power of an
irreducible up to a constant, the bound alone gives unicity
over \(k\).

\section{Heights and orbits with one coordinate fixed}\label{sec:count}

Zagier \cite{Zagier} showed that the number of positive integral
Markoff triples \(x\le y\le z\le X\) is asymptotic to a constant
times \((\log X)^2\). For \(A\in\Z[i]\) with \(|A|\ge4\),
Silverman \cite{Silverman} obtained an asymptotic formula for
the number of solutions of \eqref{eq:general} over \(\Z[i]\)
of bounded height. In both counts all three entries vary.

Here we fix \(f\) and drop the degree inequalities in \eqref{eq:fixed}.
Let \(M_f(H)\) count the solutions of \(x^2+y^2+f^2=3fxy\) in
\(k[t]\) with \(h(x,y,f)\le H\), up to interchange and simultaneous
negation. Scaling by three preserves height.

\begin{theorem}\label{thm:count}
If \(N_k(f)=1\), let \(a\le b\) be the degrees of a solution
of \eqref{eq:fixed}. For every integer \(H\ge d\),
\begin{equation}\label{eq:heights}
M_f(H)=
\begin{cases}
3\lfloor H/d\rfloor,& N_k(f)=0,\\[3pt]
3\lfloor H/d\rfloor+1+
\left\lfloor\dfrac{H-a}{d}\right\rfloor+
\left\lfloor\dfrac{H-b}{d}\right\rfloor,& N_k(f)=1 .
\end{cases}
\end{equation}
In particular, for every integer \(j\ge1\),
\[
M_f(jd)=3j+(2j-1)N_k(f).
\]
\end{theorem}

\begin{proof}
Join two classes by an edge if a Vieta involution fixing \(F\)
takes one to the other. Interchange permutes the two involutions
and simultaneous negation commutes with them. At height \(d\) the
classes with \(\max(\deg U,\deg V)=d\) are represented by
\begin{equation}\label{eq:ties}
(0,iF),\qquad (2,F+2i),\qquad (2,F-2i).
\end{equation}
Indeed, taking \(\deg V=d\), the descent lemma gives \(U=0\)
or, after simultaneous negation, \(U=2\). In the latter case
\((V-F)^2=-4\). The three classes are distinct. Each has one edge
to height \(2d\), obtained by replacing \(U\) by \(FV-U\).

By \Cref{thm:main} there is at most one other class at height \(d\).
It exists precisely when \(N_k(f)=1\). The two involutions then
give classes of heights \(d+a,d+b\). The classes are distinct
even when \(a=b\). Otherwise the unchanged entries, identifiable
by their smaller degrees, would agree up to sign. But \(U=\pm V\) gives
\[
(F-2)U^2=F^2\quad\text{or}\quad
(F+2)U^2=-F^2 .
\]
Both are impossible since \(F\pm2\) are nonconstant and coprime to
\(F\).

Above height \(d\) only one entry can have maximal degree, since
otherwise the descent lemma would force \(F\) to be constant.
Changing this entry lowers the height. Changing the other variable
increases it by \(d\). Each class above height \(d\) therefore has
a unique path down to that height. In particular two paths of
increasing height starting there cannot meet again.

Each class in \eqref{eq:ties} gives one class at each height
\(d,2d,3d,\ldots\). If \(N_k(f)=1\), there is one additional
class at height \(d\) and one along each of the two paths at
heights \(a+jd\) and \(b+jd\), respectively, for \(j\ge1\).
This gives \eqref{eq:heights}. Since \(0<a,b<d\), the additional
contribution through height \(jd\) is \(2j-1\).
\end{proof}

The degrees \(a,b\) matter between consecutive multiples of \(d\).
Take the two quartics of \S\ref{sec:intro},
\(3f_1=Z_{1,1}(t^2-1)\) and \(3f_2=Z_{3,1}(t)\).
The corresponding degrees are \((2,2)\) and \((1,3)\).
Thus \(M_{f_1}(5)=4\) and \(M_{f_2}(5)=5\), although the counts
agree at every multiple of four.

\Needspace{9\baselineskip}
\begin{corollary}\label[corollary]{cor:orbits}
The two Vieta involutions fixing \(f\), together with interchange
and simultaneous negation, have \(2+N_k(f)\) orbits on the set
of solutions over \(k[t]\).
\end{corollary}
\begin{proof}
By the uniqueness of descent above height \(d\), only moves
preserving that height remain to be considered. At \((0,iF)\)
the replacement \(iF\mapsto-iF\) leaves the class unchanged.
The involution \(V\mapsto2F-V\) interchanges the other two
classes of \eqref{eq:ties}. At a solution of \eqref{eq:fixed}
both involutions raise the height.
\end{proof}

\section{The generalized Pell equation}\label{sec:pell}

Completing the square gives a generalized Pell equation.
In the associated quadratic field it becomes a norm equation,
and each Vieta move fixing \(f\) is a composition of interchange
and multiplication by a unit. With \(F=3f\), put
\(\Delta=F^2-4\) and \(Y=2y-Fx\). Then
\begin{equation}\label{eq:pell}
x^2+y^2+f^2=Fxy\quad\Longleftrightarrow\quad
Y^2-\Delta x^2=-4f^2 .
\end{equation}
The inverse substitution \(y=(Y+Fx)/2\) turns the degree
condition in \eqref{eq:fixed} into \(\deg x\le\deg(Y+Fx)<d\).

\subsection{The continued fraction and the units}

For a nonsquare complex polynomial of even degree, Zannier
\cite{Zannier} proved that the degrees of the partial quotients
of its square root are eventually periodic. Here we can compute
the partial quotients themselves.
The polynomial \(\Delta\) is nonsquare even in \(\overline k(t)\).
A rational square root would be polynomial by integral closure, and
\((F-\sqrt\Delta)(F+\sqrt\Delta)=4\) would force \(F\) constant.
Choose \(\xi=\sqrt\Delta\) in \(k((t^{-1}))\) with polynomial
part \(F\). In the continued fraction defined by polynomial parts,
\begin{equation}\label{eq:cf}
\xi=[F;\overline{-F/2,\,2F}].
\end{equation}
In fact \((\xi-F)^{-1}=-(\xi+F)/4\) has polynomial part \(-F/2\).
Its remainder is \((F-\xi)/4\), whose reciprocal is \(F+\xi\) with
polynomial part \(2F\). The remainder is again \(\xi-F\).

Put
\[
\eps=(F+\xi)/2,\qquad
\OO=k[t,\xi]=k[t,\eps],\qquad \eps^{-1}=(F-\xi)/2 .
\]
For \(w\in k(t,\xi)\), let \(\bar w\) denote its conjugate under
the involution over \(k(t)\) sending \(\xi\) to \(-\xi\).
We write \(\Nm(w)=\Nm_{k(t,\xi)/k(t)}(w)=w\bar w\) for the field norm.
Koll\'ar \cite[(23.7)]{Kollar} describes solutions of the polynomial
Pell equation as powers of a fundamental solution, up to constants.
In our order \(\eps\) is fundamental. More precisely,
\begin{equation}\label{eq:units}
\OO^\times=k^\times\langle\eps\rangle,\qquad
\OO^{\times,1}:=\{w\in\OO^\times:\Nm(w)=1\}
=\{\pm\eps^j:j\in\Z\}.
\end{equation}

Indeed \(A_0+B\xi\in\OO\) is a unit precisely when
\(A_0^2-\Delta B^2\in k^\times\), by the norm and the inverse formula.
If \(B\ne0\), cancellation gives \(\deg A_0=d+\deg B\). At one
of the two expansions at infinity the leading terms of \(A_0\) and
\(B\xi\) add, giving pole order \(d+\deg B\). At the other expansion
the constant norm gives a zero of the same order. At the place
where \(\eps\) has a pole, the negative valuation therefore gives
a homomorphism \(\OO^\times\to\Z\) with kernel \(k^\times\).
Its least positive value is \(d\), attained by \(\eps\). This proves the first equality
in \eqref{eq:units}. The second follows since \(\Nm(\eps)=1\) and
the norm of a constant is its square.

\subsection{The inhomogeneous equation}

Every \(w\in\OO\) is uniquely of the form \(y-\eps x\) with
\(x,y\in k[t]\). Then
\begin{equation}\label{eq:norm}
w=(Y-\xi x)/2,\qquad \Nm(w)=y^2-Fxy+x^2 .
\end{equation}
Thus \eqref{eq:pell} prescribes \(\Nm(w)=-f^2\). From
\(\eps^2=F\eps-1\) one obtains
\[
\eps w=x-\eps(Fx-y),\qquad -\eps\bar w=x-\eps y .
\]
Multiplication by \(\eps\) induces \((x,y)\mapsto(Fx-y,x)\),
and the second formula gives interchange.

Denote the two places at infinity by \(\ip,\imn\), with \(\eps\)
having a pole of order \(d\) at \(\ip\). Write \(\ord_P\) for
the normalized valuation at a place \(P\). For a solution of
\eqref{eq:fixed} with \(a=\deg x\le b=\deg y<d\), we have
\begin{equation}\label{eq:poles}
-\ord_{\ip}w=d+a,\qquad -\ord_{\imn}w=b=d-a .
\end{equation}
Indeed \(\eps x\) dominates at \(\ip\) and vanishes at \(\imn\).
Multiplication by \(\eps^j\) adds \(jd\) to the first pole
order. Since \(0<a\le d/2\), two such elements in the same
\(\OO^{\times,1}\)-orbit differ at most by a sign.

In the following orbit count the elements of norm \(-f^2\)
are taken in the order \(\OO\).

\begin{corollary}\label[corollary]{cor:pell}
Modulo multiplication by \(\OO^{\times,1}\) and conjugation, the
elements of norm \(-f^2\) are represented by
\[
if,\qquad (2i-\xi)/3,\qquad y_*-\eps x_*
\]
where the last element is included only when \((x_*,y_*)\) is
a solution of \eqref{eq:fixed} over \(k[t]\).
Under multiplication by \(\OO^{\times,1}\) alone there are
exactly \(3+2N_k(f)\) orbits.
\end{corollary}

\begin{proof}
Composing \((x,y)\mapsto(Fx-y,x)\) with interchange in the
two possible orders gives the two Vieta involutions fixing \(f\).
Since interchange sends \(w\) to \(-\eps\bar w\), the first
assertion follows from \Cref{cor:orbits} and \eqref{eq:units}.
The first two representatives come from \eqref{eq:ties} after
division by three.

Conjugation fixes \(if\). At any irreducible \(p\mid f\), reduction of
\(\xi^2=\Delta\) gives the two distinct residues \(2i,-2i\).
The elements \((2i-\xi)/3\) and \((2i+\xi)/3\) vanish on opposite
components modulo \(p\), so no unit relates them.

Put \(w_*=y_*-\eps x_*\) when \(N_k(f)=1\).
If \(w_*=\pm\eps^j\bar w_*\), then \eqref{eq:poles} gives
\(jd=d+a-b=2a\). Hence \(j=1\) and \(a=b=d/2\). The formula for
interchange would imply \(x_*=\pm y_*\), excluded in the proof
of \Cref{thm:count}. Thus \(w_*,\bar w_*\) give two further
orbits.
\end{proof}

\section{Divisors and the Picard group of the order}\label{sec:pic}

We use the smooth curve to test existence and the order \(\OO\)
to count relations among the primes above \(f\). For divisor theory
see \cite{Stichtenoth}, and for the connection with generalized
Jacobians see \cite{Zannier,Serre}.

\subsection{The smooth model}
Write
\[
F^2-4=B_0^2 E,\qquad \xi=B_0 z,\qquad z^2=E(t)
\]
with \(B_0\) monic and \(E\) squarefree, retaining the leading
constant in \(E\). Then \(\deg E\) is even and positive and its
leading coefficient is a square in \(k\). Let \(C\) be the smooth
projective model. The affine ring obtained by deleting the two
places at infinity is \(\widetilde{\OO}=k[t,z]\), the integral
closure of \(\OO\) in \(k(C)\). Indeed \(z^2=E(t)\) is smooth by
squarefreeness. Its ring is finite over \(k[t]\), has the same
fraction field as \(\OO\) and is integrally closed. Thus
\[
\OO=k[t]+B_0 k[t]z\ \subseteq\ \widetilde{\OO}
=k[t]+k[t]z .
\]

The factors \(F-2,F+2\) are coprime. A prime of multiplicity \(l\)
in either factor ramifies precisely when \(l\) is odd. In fact,
after removing an even power of a local uniformizer, one takes the
square root of a uniformizer times a unit for \(l\) odd, and of a
unit for \(l\) even. In the latter case the prime splits or is inert
according as the residue of the unit is a square or a nonsquare.
Infinity is split and unramified, as is seen by dividing \(z\) by
\(t^{\deg E/2}\). In particular \(\ip,\imn\) are \(k\)-rational.
Over \(\overline k\) the cover has \(\deg E\) simple branch points,
so Riemann--Hurwitz gives
\[
g(C)=\tfrac12\deg E-1 .
\]
Write \(\Pic(C)\) for the divisor class group of \(C\) over \(k\)
and \(\Pic^0(C)\) for its subgroup of degree zero. Restriction to
the affine curve kills the classes of \(\ip,\imn\) and gives the
quotient by the subgroup they generate. Since both have degree one,
subtracting a multiple of \([\imn]\) gives a class of degree zero,
unique modulo \(\langle[\ip-\imn]\rangle\). Hence
\begin{equation}\label{eq:smoothpic}
\Pic(\widetilde{\OO})\simeq
\Pic^0(C)/\langle[\ip-\imn]\rangle .
\end{equation}
The divisor of \(\eps\) is \(d(\imn-\ip)\), so the order \(r\)
of \([\ip-\imn]\) divides \(d\). A function on \(C\) is a unit of
\(\widetilde{\OO}\) exactly when its divisor is supported at the
two points at infinity, hence is a multiple of \(\imn-\ip\).
Thus \(-\ord_{\ip}\) has image \(r\Z\) on
\(\widetilde{\OO}^{\times}\), which can strictly contain the
group \(d\Z\) in \eqref{eq:units}. Its kernel is \(k^\times\),
since \(C\) has a \(k\)-rational point.

This is the usual torsion criterion for the polynomial Pell
equation. For squarefree \(E\) of even degree at least four, a
nontrivial solution of \(a^2-Eb^2=1\) over \(\overline{k}[t]\)
exists exactly when \([\ip-\imn]\) is torsion in the Jacobian
\cite[Proposition~1.2]{BCZ}. To solve the equation for \(F^2-4\)
one must also have \(B_0\mid b\), as \Cref{ex:conic} illustrates.

\subsection{A criterion for existence}

Let \(p\) run through the monic irreducible factors of \(f\) over
\(k\), and let \(e_p=\ord_p f\) be the exponent of \(p\) in \(f\).
Each \(p\) splits into places \(P_p^+,P_p^-\) with residues
\(\eps\equiv i,-i\), respectively.
Indeed \(\eps^2-F\eps+1\) splits into distinct linear factors
modulo \(p\). For a solution of \eqref{eq:fixed} the norm and
\eqref{eq:poles} give
\begin{equation}\label{eq:divisor}
\Div(w)=
\sum_{p\mid f}\bigl(k_pP_p^++(2e_p-k_p)P_p^-\bigr)
-(d+a)\ip-b\imn ,
\end{equation}
where \(0\le k_p\le2e_p\). The finite valuations are nonnegative,
sum to \(2e_p\) above \(p\) and vanish elsewhere. Each \(P_p^\pm\)
has degree \(\deg p\), so the right side has degree zero.

If \(\gcd(x,y,f)=1\), then \(k_p\) is either \(0\) or \(2e_p\).
Indeed, if \(w\) vanished at both places over \(p\), then
\(y-ix\equiv y+ix\equiv0\pmod p\), so \(p\) would divide \(x,y,f\).

\begin{criterion}
Equation~\eqref{eq:fixed} has a solution over \(k[t]\) if and only
if there are integers \(0<a\le d/2,\ b=d-a\) and
\(0\le k_p\le2e_p\) satisfying the following conditions.
\begin{enumerate}
\item The divisor on the right of \eqref{eq:divisor} is
\(\Div(w_0)\) for some \(w_0\in k(C)^\times\).
\item The constant \(-f^2/\Nm(w_0)\) is a square in \(k^\times\).
\item Writing \(w_0=W_0+W_1z\) in \(\widetilde{\OO}\), one has
\(B_0\mid W_1\) in \(k[t]\).
\end{enumerate}
\end{criterion}

\begin{proof}
The first condition makes \(w_0\) regular away from infinity.
Adding the divisor of its conjugate gives the divisor of \(f^2\),
so \(\Nm(w_0)/f^2\in k^\times\). Generators of the full divisor
differ by a nonzero constant, which does not affect the other two
conditions. Necessity follows from \eqref{eq:norm}--\eqref{eq:divisor}.

Conversely rescale \(w_0\) by a constant to obtain \(w\) with
\(\Nm(w)=-f^2\). The last condition puts \(w\) in \(\OO\), so
\(w=y-\eps x\) with \(x,y\in k[t]\). At \(\ip\), the pole order
\(d+a\) of \(w\) exceeds the order \(b\) of \(\bar w\).
Thus \(w-\bar w=-\xi x\) gives \(\deg x=a\). At \(\imn\)
the term \(\eps x\) vanishes since \(a<d\), so \(\deg y=b\).
The norm identity gives the equation.
\end{proof}

\subsection{Relations in \(\Pic(\OO)\)}

We now return from \(\widetilde{\OO}\) to the original order
\(\OO\). Its ideal class group \(\Pic(\OO)\) consists of invertible
fractional ideals modulo principal ideals. Put
\[
\mathfrak p_p^\pm=(p,\eps\mp i),\qquad
\delta_p=[\mathfrak p_p^+]-[\mathfrak p_p^-]\in\Pic(\OO).
\]
Reduction modulo \(p\mid f\) identifies \(\OO/(p)\) with the product
of two copies of \(k[t]/(p)\). Hence \(\mathfrak p_p^+\) and
\(\mathfrak p_p^-\) are comaximal and their product is \((p)\).
In particular both are invertible. At either prime the maximal ideal
of the local ring is generated by \(p\), so these one-dimensional
Noetherian local domains are discrete valuation rings.

\Needspace{19\baselineskip}
\begin{theorem}\label{thm:relations}
Let \(e=(e_p)_{p\mid f}\). For an integer vector \(j=(j_p)_{p\mid f}\)
with \(|j_p|\le e_p\) define the integral ideal
\[
I_j=\prod_{p\mid f}
(\mathfrak p_p^+)^{e_p+j_p}
(\mathfrak p_p^-)^{e_p-j_p}.
\]
Then \(I_j\) is principal if and only if \(\sum_p j_p\delta_p=0\).
If \(I_j=(w)\), the class
\[
\lambda(j)=[-\Nm(w)/f^2]\in k^\times/k^{\times2}
\]
is well defined. It measures the obstruction to choosing a
generator of \(I_j\) of norm \(-f^2\). Exactly \(3+2N_k(f)\)
vectors in the indicated bounds give principal ideals with
trivial \(\lambda(j)\).

If \(k\) is algebraically closed, there are exactly three or five
relations in these bounds. They include \(0,e,-e\), and any two
further vectors are negatives of one another. For \(g=\gcd_{p\mid f}e_p\)
one has
\begin{equation}\label{eq:order}
\ord_{\Pic(\OO)}\left(\sum_{p\mid f}(e_p/g)\delta_p\right)
=\frac{g}{\gcd(g,2)} .
\end{equation}
\end{theorem}

\begin{proof}
Since \(I_0=(f)\), subtracting its class gives
\([I_j]=\sum_p j_p\delta_p\). Conjugation interchanges the two
primes above each \(p\), so \(I_j\overline{I_j}=(f^2)\).
If \(I_j=(w)\), it follows that \(\Nm(w)/f^2\) is a unit of
\(\OO\) fixed by conjugation, hence a constant. Changing the generator
multiplies this quotient by the norm of a unit, a square by
\eqref{eq:units}. Thus \(\lambda(j)\) is well defined and is
trivial exactly when some generator has norm \(-f^2\).

Conversely, any \(w\in\OO\) of norm \(-f^2\) divides \(f^2\) in
\(\OO\). Its ideal is the unit ideal locally away from \(f\), including
at every singular prime. At the two primes over \(p\mid f\) its
valuations are nonnegative and sum to \(2e_p\), so they determine
a unique \(j_p\) in the stated interval. The ideals \((w)\) and
\(I_j\) agree at every maximal localization and are therefore equal.
All generators of a fixed ideal with this norm form one orbit under
\(\OO^{\times,1}\). The count follows from \Cref{cor:pell}.

Suppose now that \(k\) is algebraically closed. The square condition
is automatic. The elements \(if,(2i-\xi)/3,(2i+\xi)/3\) have vectors
\(0,e,-e\), respectively, and conjugation negates the vector.
Let \(r\) be the order of \(\eta=\sum_p(e_p/g)\delta_p\). Since \(e\)
is a relation, \(r\mid g\). Among the vectors \(h(e/g)\) with
\(-g\le h\le g\), precisely \(2g/r+1\) give relations. There are at
most five in all, so \(g/r\le2\). If \(g\) is odd this gives \(r=g\).

If \(g\) is even, write \(F=iu^2\) with \(u\in k[t]\).
Then \((U,V)=(u,iu)\) solves \eqref{eq:scaled} with both degrees
equal to \(d/2\). The corresponding element is \(w=u(i-\eps)/3\).
Since
\[
F=(\eps-i)(\eps+i)/\eps,
\]
\(\eps-i\) has orders \(e_p,0\) at \(\mathfrak p_p^+,\mathfrak p_p^-\),
respectively. Hence \(w\) has orders \(3e_p/2,e_p/2\), giving
the relation \(e/2\). Thus \(r\mid g/2\), and \(r\ge g/2\)
proves \eqref{eq:order}.
\end{proof}

\Needspace{12\baselineskip}
\section{Examples}\label{sec:examples}

In the first four examples take \(k=K=\Q(i)\) and \(F=3f\).

\begin{example}\label{ex:irred}
If \(f\) is irreducible in \(K[t]\), a solution of
\eqref{eq:fixed} over \(K\) would give
\(f\mid(x+iy)(x-iy)\). Both factors have degree less than \(\deg f\),
so one must vanish. Hence \(y=\pm ix\) and \(f=3xy=\pm3ix^2\),
a contradiction. Take \(f=t^2-3\), which is irreducible since
\(\sqrt3\notin K\). In this case even \(\overline K\) gives
no solution of \eqref{eq:fixed}. Indeed \eqref{eq:extract}
gives \(B_2=t\) and \(F-3B_2^2=-9\notin\{0,1,-1\}\).
\end{example}

\begin{example}\label{ex:quadratic}
Take \(f=3t^2+2it-\tfrac23\), so \(F=(3t+i)^2-1\).
Since \(F-2=(3t+i)^2-3\) is irreducible over \(K\), there is
only one choice up to sign in \Cref{prop:crt}.
Taking \(B=-2i\) gives \(H=F+2,\ B^2+4H=(6t+2i)^2\), hence
\[
(x,y)=(t,t+2i/3).
\]
Indeed \(x^2+y^2=2t^2+4it/3-4/9=2f/3\) and \(3xy=f+2/3\).

To illustrate the role of the exponent in \(p^e\), take
\(F=(t^2+i)^2-1\). Then \(F+2=t^2(t^2+2i)\), and
\((U,V)=(t^2,t^2+2i)\) has \(UV=F+2\) and \((U-V)^2=-4\).
These identities give \eqref{eq:scaled}. In the test using \(F+2\),
\(U+V=2t^2+2i\) has residue \(2i\) modulo the full power \(t^2\).
\end{example}

\begin{example}\label{ex:scalar}
Let \(F=2it^2\). For \(u=\sqrt2\,t\), the pair \((u,iu)\)
solves \eqref{eq:scaled}. Since \(c^2=2\) is nonsquare in \(K\),
\Cref{cor:field} excludes a solution of \eqref{eq:fixed} over \(K\).
As in the proof of \Cref{thm:relations}, \(t(i-\eps)\) has orders
\(3,1\) above \(t\), hence generates \(I_j\) with \(j_t=1\). But
\[
\Nm\bigl(t(i-\eps)\bigr)=-iFt^2=2t^4,\qquad
-f^2=4t^4/9.
\]
Thus \(\lambda(j)=[9/2]\) is nontrivial. The ideal is principal
and none of its generators has the required norm.
\end{example}

\Needspace{7\baselineskip}
\begin{example}\label{ex:conic}
A function of norm \(-f^2\) may lie outside \(\OO\).
Take \(F=t^3-3t\). Then
\[
F^2-4=(t^2-1)^2(t^2-4),\qquad z^2=t^2-4,\qquad \xi=(t^2-1)z .
\]
Writing \(h=(t+z)/2\) gives \(t=h+h^{-1}\), \(z=h-h^{-1}\)
and \(\eps=h^3\). Thus \(\widetilde{\OO}=K[h,h^{-1}]\).
The images of \(-\ord_{\ip}\) on \(\widetilde{\OO}^{\times}\)
and \(\OO^\times\) are \(\Z\) and \(3\Z\), respectively.

\Needspace{7\baselineskip}
Here \(a=1,b=2\) and \(f=t(t^2-3)/3\). In \eqref{eq:divisor},
let \(k_p\) be \(0\) or \(2\) for each of \(p=t,t^2-3\).
For \(\alpha,\beta\in\{1,-1\}\), the four divisors so obtained
are the divisors of the functions
\[
w_{\alpha,\beta}=
\frac{(h+\alpha i)^2(z-\beta i)^2}{3}.
\]
Since \(\Nm(h+\alpha i)=\alpha it\) and \(\Nm(z-\beta i)=3-t^2\),
the norm is \(-f^2\). The poles have orders \(4,2\) since \(h\) has
divisor \(\imn-\ip\) and \(z\) has a simple pole at both infinities.
At \(h=-\alpha i\) we have \(t=0,\ \eps=\alpha i\), and at
\(z=\beta i\) we have \(t^2=3,\ \eps=\beta i\).

On expanding, the coefficient of \(z\) in \(w_{\alpha,\beta}\) is
\[
\frac{(t^2-4+2\alpha\beta-\beta it)
(t+(2\alpha-\beta)i)}{6}.
\]
Neither factor vanishes at \(t=\pm1\), so divisibility by \(t^2-1\)
fails for every nonzero scalar multiple of each generator.

In fact \eqref{eq:fixed} has no solution even over \(\overline K\).
The only possible \(n>1\) in \eqref{eq:extract} is \(3\), with
\(B_3=t\) and \(h_3=-3\). Neither \(C_{Z_{2,1}}=-1\) nor
\(C_{P_{2,1}}=-5/3\) satisfies \eqref{eq:filter}.
\end{example}

\begin{example}\label{ex:charfive}
In characteristic five unicity fails. Take
\(i=2\) in \(\FF_{25}=\FF_5(\omega)\), where \(\omega\) satisfies
the irreducible polynomial \(X^2+X+1\). Put \(F=t^3-1\).
For \(z=t,\omega t,\omega^2t\) take \(U=z+2,\ V=z^2+3z\) and
\((x,y,f)=(U,V,F)/3\). Writing \(G=z^3-1\), we obtain over \(\Z\)
\[
U^2+V^2+G^2-UVG
=-5z^5-5z^4+5z^3+15z^2+10z+5 .
\]
This vanishes modulo five and \(G=F\). The linear entries have
distinct slopes and the same nonzero constant term, so these pairs
are inequivalent.

These three classes exhaust the solutions of \eqref{eq:fixed}
for this \(f\). Indeed descent still gives \eqref{eq:presentation}
with \(\deg T=3\) and \(u\) affine. After centering, the linear
coefficient of \(Z_{2,1}=i(s^3-s)\) is nonzero and that of \(F\)
is zero. The other possibility is
\[
P_{2,1}(s)=(s+i)(s^2+is-2)=(s-2)^3-1 .
\]
Comparing coefficients in \(\sigma((at+b)^3-1)=t^3-1\) gives
\(b=0,\ \sigma=1,\ a^3=1\). Thus \(u=at+2\) yields precisely the
three pairs above. The coefficient \(-5/3\) for \(P_{2,1}\) in
\Cref{lem:coeff} vanishes in this characteristic.
Degree three is minimal, since descent excludes degree one and
the quadratic argument of \Cref{prop:equal} applies in
characteristic five.
\end{example}

\Needspace{6.5\baselineskip}
\section*{Disclosure of AI use}
After trying unsuccessfully to prove the classical Markoff unicity
conjecture, the author turned to its analogue over polynomial rings.
Some of the results of the paper were presented using ChatGPT.
The author used these
tools to formulate and test conjectures, develop and check proofs,
carry out symbolic computations and prepare the manuscript.
The author takes full responsibility for the paper.

\end{document}